\documentclass[10pt]{article}
\usepackage[OT1]{fontenc}

\usepackage{microtype}
\usepackage[letterpaper,hmargin=1in,top=.88in,bottom=.88in]{geometry}
\usepackage{amsmath,amssymb,amsthm}
\usepackage{float,tikz}
\usepackage[hidelinks]{hyperref}
\makeatletter
\renewcommand{\@maketitle}{%
  \null\vskip 1em
  \begin{center}
    {\normalfont\normalsize\bfseries\MakeUppercase{\@title}\par}
    \ifx\@author\@empty\else
      \vskip 1.2em
      {\normalfont\footnotesize\MakeUppercase{\@author}\par}
    \fi
  \end{center}
  \vskip .6em}
\renewcommand{\@seccntformat}[1]{\textup{\csname the#1\endcsname.}\quad}
\renewcommand{\section}{\@startsection{section}{1}{\z@}%
  {-3.5ex \@plus -1ex \@minus -.2ex}{1.5ex \@plus .2ex}%
  {\normalfont\normalsize\scshape\centering}}
\renewcommand{\subsection}{\@startsection{subsection}{2}{\z@}%
  {-3.25ex \@plus -1ex \@minus -.2ex}{1ex \@plus .2ex}%
  {\normalfont\normalsize\bfseries}}
\makeatother
\renewenvironment{abstract}
  {\footnotesize
   \list{}{\leftmargin=2.5em\rightmargin=2.5em
     \topsep=0pt\partopsep=0pt\parsep=0pt\itemsep=0pt}
   \item\relax\noindent\textsc{\abstractname.}\enspace\ignorespaces}
  {\endlist\vspace{1em}}
\newtheorem{theorem}{Theorem}

\newtheorem{lemma}{Lemma}[subsection]

\newtheorem{proposition}{Proposition}[section]
\newtheorem{decompositiontheorem}{Theorem}[section]
\theoremstyle{definition}
\newtheorem{definition}{Definition}[section]
\theoremstyle{plain}
\newcommand{\dom}{\operatorname{dom}}
\newcommand{\Prb}{\mathbb P}
\newcommand{\E}{\mathbb E}
\newcommand{\drawsudokugrid}{%
  \draw[step=1,black!55,line width=.25pt] (0,0) grid (9,9);
  \draw[step=3,black,line width=.65pt] (0,0) grid (9,9);
  \draw[black,line width=.9pt] (0,0) rectangle (9,9);
}
\title{How many clues determine a unique Sudoku?}
\author{Jingqi Li}
\date{}
\begin{document}
\maketitle
\begin{abstract}
We confirm a conjecture given by Mahdian and Mahmoodian~\cite{Mahdian} by proving that every defining set for an $n$-Sudoku has size $\Omega(n^4)$. We encode Sudoku completion as a hypergraph decomposition problem and apply Keevash's partite decomposition theorem~\cite{Keevash} to construct a second completion whenever there are too few clues.
\end{abstract}

\section*{Introduction}
Modern Sudoku first appeared in 1979 as \emph{Number Place} in the American magazine \emph{Dell Pencil Puzzles and Word Games} and is generally credited to Howard Garns. The Japanese puzzle publisher Nikoli introduced it to its readers in 1984 and later adopted the name Sudoku. The puzzle gained an international audience after \emph{The Times} began publishing it in 2004~\cite{Delahaye}. In the standard puzzle, some cells of a $9\times9$ grid divided into nine $3\times3$ boxes are given as clues. The goal is to fill the remaining cells so that each of the digits $1,\ldots,9$ appears exactly once in each row, each column and each box. A standard $9\times9$ puzzle often starts with about 25 clues~\cite{Eppstein}. We ask how few clues can an $n$-Sudoku puzzle have and still admit a unique completion? 

An \emph{$n$-Sudoku} is an $n^2\times n^2$ grid partitioned into $n^2$ boxes of size $n\times n$. A \emph{legal filling} assigns an integer from $1$ to $n^2$ to each cell so that each of these integers appears exactly once in each row, each column and each box. We call each number a \emph{symbol}.
A \emph{defining set} for a legal filling $S$ is a set of entries of $S$ for which $S$ is the unique legal filling that agrees with those entries. Let $c(n)$ be the minimum size of a defining set over all legal fillings of an $n$-Sudoku. A legal filling of an $n$-Sudoku is therefore a Latin square of order $n^2$ with the additional requirement that each symbol appear exactly once in each box.

Keedwell studied small defining sets for the standard $9\times9$ puzzle~\cite{Keedwell}. For this board size, McGuire, Tugemann and Civario established that $c(3)=17$. Their exhaustive search ruled out puzzles with $16$ clues and a unique completion~\cite{McGuire}. The same question arises for grids with rectangular boxes. Lass used grid symmetries to reduce the search and showed that the exact minimum for an $8\times8$ grid with $2\times4$ boxes is $14$ clues~\cite{Lass}.

Herzberg and Murty framed Sudoku completion as a graph coloring problem~\cite{HerzbergMurty}. Each cell is a vertex, each digit is a color, and cells that share a row, column or box must receive different colors. The clues prescribe colors at selected vertices, so a defining set gives a partial coloring with a unique extension. Herzberg and Murty asked whether $c(n)=o(n^4)$. Cooper and Kirkpatrick used the graph coloring framework to obtain bounds on critical sets for general $n$~\cite{CooperKirkpatrick}.

In 2016, Mahdian and Mahmoodian conjectured that $c(n)=\Theta(n^4)$~\cite{Mahdian}.  For ordinary Latin squares, Hatami and Qian proved that the smallest defining set has size quadratic in the side length~\cite{HatamiQian}. More recently, Eppstein and Zhang proved that a majority of legal fillings of an $n$-Sudoku require $n^4-O(n^4/\log n)$ clues~\cite{Eppstein}. A lower bound on $c(n)$ must also cover the grids with the smallest defining sets. 

In this paper, we prove the following 

\begin{theorem}\label{thm:clues}
There are absolute constants $\varepsilon>0$ and $n_0$ such that, for every $n\ge n_0$, every legal filling $S$ of an $n$-Sudoku, and every subset $P$ of at most $\varepsilon n^4$ entries of $S$, there is a second legal filling $S'\ne S$ agreeing with every entry of $P$. Consequently $c(n)=\Theta(n^4)$.
\end{theorem} 
which confirm the conjecture.

The proof begins in Section~\ref{sec:counting-filling} with counting estimates that let us fill selected cells while preserving the given clues. The constraints left by this partial filling become the edges of a hypergraph, turning completion into a decomposition problem as shown in ~\ref{sec:hypergraph}. In \ref{sec:relabel}, we apply  probabilistic method to show there exists a choice of coordinate labels  ensuring that the residual hypergraph is locally dense . Finally in \ref{sec:decomposition}, with these local estimates in place, we verify the hypotheses of Keevash's partite decomposition theorem  and apply it to obtain a second completion.

\begin{figure}[H]
\centering
\begin{tikzpicture}[x=5.5mm,y=5.5mm]
  \drawsudokugrid
  \foreach \r/\c/\d in {1/6/7,2/1/8,2/2/1,2/4/5,2/9/4,3/7/9,3/9/5,
    4/5/2,4/7/7,4/8/4,5/3/6,5/6/4,5/9/9,6/3/8,6/6/3,6/7/2,
    7/2/6,7/3/7,7/5/4,8/1/4,8/2/8,8/3/1,9/4/7,9/5/5,9/8/8} {
    \node at ({\c-.5},{9.5-\r}) {\d};
  }
\end{tikzpicture}
\caption{A $3$-Sudoku puzzle with $25$ clues and a unique completion.}
\label{fig:sudoku-example}
\end{figure}

\section{Counting and filling}\label{sec:counting-filling}

\begin{figure}[H]
\centering
\begin{tikzpicture}[x=4.4mm,y=4.4mm]
  \fill[blue!16] (0,3) rectangle (9,6);
  \drawsudokugrid
  \node[font=\small] at (4.5,-.7) {Band};
  \begin{scope}[xshift=5.15cm]
    \fill[orange!24] (3,0) rectangle (6,9);
    \drawsudokugrid
    \node[font=\small] at (4.5,-.7) {Stack};
  \end{scope}
\end{tikzpicture}
\caption{A band and a stack in a $3$-Sudoku. Each highlighted strip consists of three boxes.}
\label{fig:band-stack}
\end{figure}
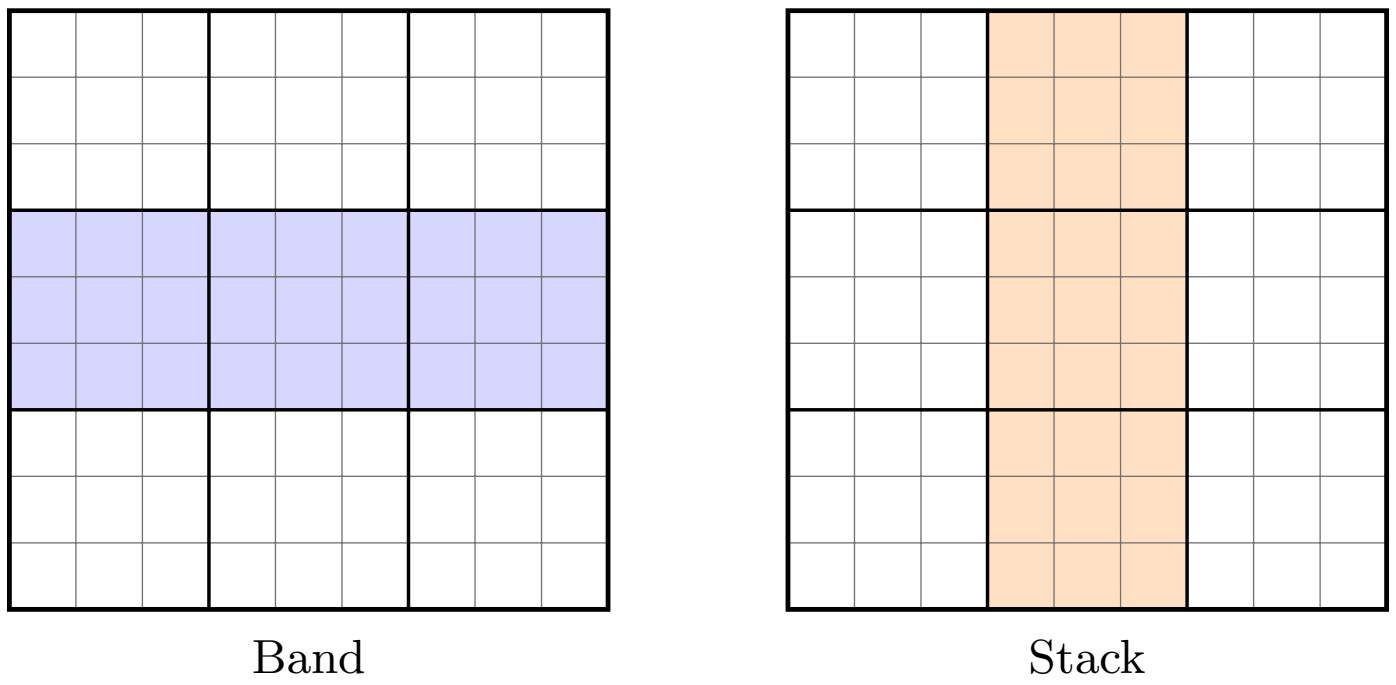

A \emph{band} is the union of $n$ horizontally consecutive boxes, and a \emph{stack} is the union of $n$ vertically consecutive boxes (Figure~\ref{fig:band-stack}).

A \emph{partial filling} $A$ of an $n$-Sudoku assigns a symbol from $\{1,\ldots,n^2\}$ to each cell in a subset of the grid. We write $\dom(A)$ for this subset. A partial filling is \emph{proper} if no symbol appears more than once in any row, column or box.

Write $[m]=\{1,\ldots,m\}$. Fix a legal filling $S$ of an $n$-Sudoku and let $U_0$ be the partial filling obtained by retaining some of its entries. Let $N=n^2$ and $P=\dom(U_0)$. Assume that $|P|\le \tau^{32}n^4$, where $\tau>0$ is a sufficiently small absolute constant to be chosen later. We wish to  construct a proper partial filling $U$ that extends $U_0$, differs from $S$ at a cell chosen outside $P$, and leaves sufficiently many choices to complete the board.

For the estimates below, we regard $\tau$ as fixed and take $n$ sufficiently large in terms of $\tau$. For $B\ge0$, the notation $O(B)$ denotes a quantity whose absolute value is at most $CB$ for some absolute constant $C$ independent of both $\tau$ and $n$.

\subsection{Heavy objects and fixed entries}

We start from the initial partial filling $U_0$. A \emph{clue} is a cell filled in $U_0$, together with its assigned symbol.

\begin{definition}\label{def:heavy-units}
A row, column or box is \emph{heavy} if it contains at least $\tau^{16}N$ clues. A symbol is heavy if it occurs in at least $\tau^{16}N$ clues. A band is heavy if it contains at least $\tau^8n$ heavy rows or at least $\tau^8n$ heavy boxes. For a stack use the same definition with columns in place of rows.
\end{definition}

We show that the quantity of the heavy objects has an upper bound.

\begin{lemma}\label{lem:heavy-counts}
There are at most $\tau^{16}N$ heavy units of each of the four kinds (rows, columns, boxes and symbols), at most $2\tau^8n$ heavy bands and at most $2\tau^8n$ heavy stacks.
\end{lemma}
\begin{proof}
Fix one of the four kinds of units and let $q_A$ count the clues belonging to a unit $A$ of that kind. Each clue contributes to exactly one such count. For the family $\mathcal H$ of heavy units of this kind,
\[
 \tau^{16}N|\mathcal H|\le\sum_{A\in\mathcal H}q_A
 \le |P|\le\tau^{32}n^4,
\]
so $|\mathcal H|\le\tau^{16}N$. Let $\mathcal B_R$ be the bands with at least $\tau^8n$ heavy rows and $\mathcal B_B$ the bands with at least $\tau^8n$ heavy boxes. Each row or box belongs to a unique band, so
\[
 \begin{aligned}
 \tau^8n|\mathcal B_R|&\le\sum_{D\in\mathcal B_R}\#\{\text{heavy rows in }D\}\le\tau^{16}N,\\
 \tau^8n|\mathcal B_B|&\le\sum_{D\in\mathcal B_B}\#\{\text{heavy boxes in }D\}\le\tau^{16}N.
 \end{aligned}
\]
Thus the number of heavy bands is $|\mathcal B_R\cup\mathcal B_B|\le |\mathcal B_R|+|\mathcal B_B|\le2\tau^8n$. Interchanging rows and columns gives the bound for stacks.
\end{proof}

A band, stack or symbol is \emph{active} if it is not heavy. An active row is a nonheavy row in an active band, and an active column is defined in the same way. An active box is a nonheavy box in an active band and an active stack.

Starting from $U_0$, copy from $S$ all entries in the heavy bands, stacks, rows, columns and boxes. Write $U_1$ for the resulting extended proper partial filling. Its entries will stay fixed throughout the proof.

\begin{lemma}\label{lem:pinned-loads}
In $U_1$, each active row, column and box contains $O(\tau^8N)$ entries, and each active symbol occurs $O(\tau^8N)$ times. Each active band and stack contains $O(\tau^8 n^3)$ entries.
\end{lemma}
\begin{proof}
Let $R$ be an active row. The entries of $U_1$ in $R$ come from four sources. In the order shown below, these are the clues in $R$, the heavy stacks, the heavy columns and the heavy boxes in its band. Each heavy stack and each of those boxes meets $R$ in $n$ cells. By Lemma~\ref{lem:heavy-counts} and the definition of an active band,
\[
 \bigl|\dom(U_1)\cap R\bigr|
 \le \tau^{16}N+(2\tau^8n)n+\tau^{16}N+(\tau^8n)n
 =(3\tau^8+2\tau^{16})N.
\]
The same bound holds for an active column by interchanging rows and columns. An active box $B$ lies in an active band and an active stack. Its entries come from its clues, the heavy rows of its band and the heavy columns of its stack. Each such row or column contributes at most $n$ cells, so
\[
 \bigl|\dom(U_1)\cap B\bigr|\le \tau^{16}N+2(\tau^8n)n=O(\tau^8N).
\]

Now let $s$ be an active symbol. In $S$ it occurs $n$ times in each heavy band or stack and once in each heavy row, column or box. Adding the clues with symbol $s$ gives
\[
 \#\{x\in\dom(U_1): U_1(x)=s\}
 \le \tau^{16}N+n(4\tau^8n)+3\tau^{16}N=O(\tau^8N).
\]
Finally, in an active band $D$, at most $\tau^8n$ rows are heavy. Each heavy row has $N$ cells and the other rows satisfy the bound above. Thus
\[
 \bigl|\dom(U_1)\cap D\bigr|
 \le (\tau^8n)N+n(3\tau^8+2\tau^{16})N=O(\tau^8n^3).
\]
The stack bound follows similarly.
\end{proof}

\subsection{Saturating symbols and balancing line loads}

For a partial filling $A$, a band or stack $D$, and a symbol $s \in [n^2]$, let $d_A(D,s)$ denote the number of occurrences of $s$ in $D$. When $D$ and $s$ are active, mark the pair $(D,s)$ if $d_{U_1}(D,s)>\tau^4n$.

\begin{lemma}\label{lem:marked-pairs}
Each active band or stack belongs to $O(\tau^4N)$ marked pairs. For each active symbol there are $O(\tau^4n)$ marked bands and $O(\tau^4n)$ marked stacks.
\end{lemma}
\begin{proof}
Fix an active band or stack $D$. By Lemma~\ref{lem:pinned-loads},
\[
 \tau^4n \cdot\,\#\{s:(D,s)\text{ is marked}\}
 \le \sum_{s:(D,s)\,\text{marked}}d_{U_1}(D,s)
 \le |\dom(U_1)\cap D|=O(\tau^8n^3).
\]
Division by $\tau^4n$ gives $O(\tau^4N)$ marked symbols. Similarly, for a fixed active symbol $s$, the bands are disjoint, so
\[
 \tau^4n\,\#\{D:\ D\text{ is a band and }(D,s)\text{ is marked}\}
 \le \sum_{D:\,D\text{ a band}}d_{U_1}(D,s)=O(\tau^8N).
\]
Dividing gives $O(\tau^4n)$ marked bands. The same sum over stacks gives the bound for marked stacks.
\end{proof}

Extend $U_1$ to $U_2$ by copying from $S$ every occurrence of a heavy symbol and, for every marked pair $(D,s)$, every occurrence of $s$ in $D$. Each marked pair now accounts for $n$ entries, one in each of the $n$ boxes of $D$.

\begin{lemma}\label{lem:saturated-loads}
In $U_2$, each active box contains $O(\tau^4 N)$ entries and each active band or stack contains $O(\tau^4n^3)$ entries. For every unmarked pair $(D,s)$ with $D$ and $s$ active, $d_{U_2}(D,s)=O(\tau^4n)$.
\end{lemma}
\begin{proof}
An active box $B$ gains at most one entry per heavy symbol and one per symbol marked in its band or stack. By Lemmas~\ref{lem:heavy-counts}, \ref{lem:pinned-loads} and~\ref{lem:marked-pairs},
\[
 |\dom(U_2)\cap B|
 \le O(\tau^8N)+\tau^{16}N+O(\tau^4N)+O(\tau^4N)
 =O(\tau^4N).
\]
In an active band $D$, each heavy symbol and each symbol marked in $D$ can add at most $n$ entries. Each marked stack--symbol pair can add at most one, because its stack meets $D$ in one box. There are at most $n\cdot O(\tau^4N)$ marked stack--symbol pairs, so
\[
 |\dom(U_2)\cap D|
 \le O(\tau^8n^3)+n\bigl(\tau^{16}N+O(\tau^4N)\bigr)+n\cdot O(\tau^4N)
 =O(\tau^4n^3).
\]
Interchanging bands and stacks gives the other occupancy bound.

If $(D,s)$ is an unmarked active band--symbol pair, new occurrences of $s$ in $D$ can come only from stacks marked for $s$, at most one per stack. Therefore
\[
\begin{aligned}
 d_{U_2}(D,s)
 &\le d_{U_1}(D,s)+\#\{D':\ D'\text{ is a stack and }(D',s)\text{ is marked}\}\\
 &\le \tau^4n+O(\tau^4n)=O(\tau^4n).
\end{aligned}
\]
The same estimate for a stack--symbol pair follows by interchanging bands and stacks.
\end{proof}

We now turn the problem  into a graph coloring problem . We use alternating paths to move symbols within their boxes while keeping the entries of $U_1$ fixed. This lets us spread the entries more evenly across the rows and columns.

\begin{lemma}\label{lem:alternating-path-balance}
Let $G$ be a finite bipartite graph with prescribed colors on some edges, and suppose these prescriptions extend to a proper edge coloring from a fixed finite palette. Among such colorings, choose one minimizing $\sum_i y_i^2$, where $y_i$ is the number of edges of color $i$. If $p_i$ edges are prescribed to have color $i$, then for any two colors $i,j$,
\[
 |y_i-y_j|\le p_i+p_j+1.
\]
\end{lemma}
\begin{proof}
By symmetry assume $y_i\ge y_j$. If $y_i-y_j\le1$, the bound holds. Otherwise, consider the subgraph formed by the edges of colors $i$ and $j$. Its nontrivial components are alternating paths and even cycles. Let $a_i$ and $a_j$ count the paths with one more edge of color $i$ and $j$, respectively. The other components contribute equally to the two color counts, so
\[
 y_i-y_j=a_i-a_j\le a_i.
\]
If a path counted by $a_i$ contains no prescribed edge, swapping its two colors gives another proper coloring extending the prescriptions. The change in the sum of squares is
\[
 (y_i-1)^2+(y_j+1)^2-y_i^2-y_j^2=-2(y_i-y_j-1)<0,
\]
contrary to minimality. Each of the $a_i$ paths therefore contains a prescribed edge of color $i$ or $j$. The paths are disjoint, so $a_i\le p_i+p_j$.
\end{proof}

\begin{lemma}\label{lem:balanced-loads}
There is a proper filling $U'_2$ extending $U_1$ in which each symbol occurs in precisely the same boxes as in $U_2$, and each active row and column contains $O(\tau^4N)$ entries. In particular all conclusions of Lemma~\ref{lem:saturated-loads} hold for $U'_2$.
\end{lemma}
\begin{proof}
Fix a band $D$. Construct a bipartite graph $G_D$ with the grid columns on one side and the symbols in $[N]$ on the other. For each filled cell $(r,c)$ of $U_2$ in $D$, draw an edge from column $c$ to the symbol $s=U_2(r,c)$ and give the edge color $r$. Thus the colors are the rows of $D$. Every edge joins the two vertex classes, and a given pair $(c,s)$ can occur at most once because $U_2$ uses each symbol at most once in a column. Hence $G_D$ is simple.

An edge coloring is proper if the edges incident to each vertex have distinct colors. At a column vertex $c$, two edges of the same color $r$ would place two symbols in the cell $(r,c)$. At a symbol vertex $s$, two edges of color $r$ would place $s$ twice in row $r$. Since $U_2$ is a proper filling, its row labels give a proper edge coloring of $G_D$.

Prescribe the colors of the edges corresponding to entries of $U_1$ and apply Lemma~\ref{lem:alternating-path-balance}. For each edge $(c,s)$ with new color $r$, put $s$ in cell $(r,c)$. Properness of the new coloring ensures that each cell receives at most one symbol and that each symbol occurs at most once in each row. Each symbol stays in its original column and box, so their constraints are preserved, and the prescribed colors keep all entries of $U_1$ fixed. Write $y_i$ for the new number of entries in row $i$ and $p_i$ for the number fixed by $U_1$.

In an active band $D$, let $I$ be the set of active row labels. Then $|I|\ge(1-\tau^8)n$. The total number of entries in $D$ is unchanged by recoloring. By Lemma~\ref{lem:saturated-loads}, an active label $j$ of minimum load satisfies
\[
 y_j\le \frac{1}{|I|}\sum_{i\in I}y_i
 \le \frac{|\dom(U_2)\cap D|}{(1-\tau^8)n}
 =O(\tau^4N).
\]
For each active label $i$, Lemma~\ref{lem:pinned-loads} gives $p_i,p_j=O(\tau^8N)$. Hence
\[
 y_i\le y_j+p_i+p_j+1=O(\tau^4N)+O(\tau^8N)+1=O(\tau^4N).
\]
Next, in each stack form the analogous graph on physical rows and symbols, color its edges by physical column, and again prescribe every $U_1$ entry. The first operation preserves the stack totals. Applying the same lemma and averaging over the active columns gives the column bound. The second operation keeps each entry in its row and box, so it preserves the row bounds and all box--symbol incidences.
\end{proof}

\subsection{Filling the marked segments}

A horizontal \emph{segment} consists of the $n$ cells of a row in one box, and a vertical segment consists of the $n$ cells of a column in one box. In an active box, mark a horizontal segment of an active row or a vertical segment of an active column if it contains at least $\tau^2n$ entries of $U'_2$.

\begin{lemma}\label{clm:marked-segments}
For either direction there are $O(\tau^2n)$ marked segments in each active box and $O(\tau^2n^2)$ in each active band or stack. Each active row has $O(\tau^2n)$ marked horizontal segments, and each active column has $O(\tau^2n)$ marked vertical segments.
\end{lemma}
\begin{proof}
Fix one direction and let $\mathcal M$ consist of the marked segments in that direction contained in the unit $D$ under consideration. The segments in $\mathcal M$ are disjoint, so
\[
 \tau^2n\,|\mathcal M|
 \le \sum_{L\in\mathcal M}|\dom(U'_2)\cap L|
 \le |\dom(U'_2)\cap D|.
\]
Applying Lemmas~\ref{lem:saturated-loads} and~\ref{lem:balanced-loads} to the right-hand side gives
\[
 \begin{aligned}
 |\mathcal M|&\le \frac{O(\tau^4N)}{\tau^2n}=O(\tau^2n)
   &&\text{in an active box, row or column},\\
 |\mathcal M|&\le \frac{O(\tau^4n^3)}{\tau^2n}=O(\tau^2n^2)
   &&\text{in an active band or stack}.
 \end{aligned}
\]
For an active row we take horizontal segments, and for an active column we take vertical segments.
\end{proof}

Let $W$ be the union of $\dom(U'_2)$ and all marked segments. The next counts depend only on $W$, so they apply to any filling on $W$ extending $U'_2$.

\begin{lemma}\label{lem:segment-loads}
The set $W$ occupies $O(\tau^2N)$ cells of each active row, column and box, and $O(\tau^2 n^3)$ cells of each active band and stack. In each unmarked segment of an active row or column in an active box, it occupies $O(\tau^2n)$ cells.
\end{lemma}
\begin{proof}
In an active row $R$, a marked horizontal segment adds at most $n$ cells. A marked vertical segment in the band of $R$ adds at most one cell to $R$. Lemma~\ref{clm:marked-segments} therefore gives
\[
 |W\cap R| \le |\dom(U'_2)\cap R| + n\cdot O(\tau^2n)+O(\tau^2n^2)
 = O(\tau^2N).
\]
The column bound follows by interchanging rows and columns. For an active box $B$ and an active band or stack $D$, each marked segment of either orientation adds at most $n$ cells. Using the counts from the same lemma yields
\[
 \begin{aligned}
 |W\cap B|&\le O(\tau^4N)+n\cdot O(\tau^2n)=O(\tau^2N),\\
 |W\cap D|&\le O(\tau^4n^3)+n\cdot O(\tau^2n^2)=O(\tau^2n^3).
 \end{aligned}
\]
Finally, an unmarked segment $L$ of an active row or column in an active box has fewer than $\tau^2n$ entries of $U'_2$. Only perpendicular marked segments in its box can add cells to $L$, at most one each. Thus
\[
 |W\cap L|\le |\dom(U'_2)\cap L|+O(\tau^2n)
 \le \tau^2n+O(\tau^2n)=O(\tau^2n).
\]
\end{proof}

To construct a proper filling $U_3$ on $W$, fill the cells of $W\setminus\dom(U'_2)$ successively. Each empty cell belongs to an active row, column and box because all others were filled in $U_1$. Let $A$ be the current partial filling and let $R,C,B$ be the row, column and box of the next cell. By Lemma~\ref{lem:segment-loads}, the number of symbols already present in these units is at most
\[
 |\dom(A)\cap R|+|\dom(A)\cap C|+|\dom(A)\cap B|=O(\tau^2N).
\]
Also exclude any symbol already occurring at least $\lfloor\tau n\rfloor$ times in the cell's band or stack. Each of these two units $D$ is active, and
\[
 \begin{aligned}
 \lfloor\tau n\rfloor\,\#\{s:d_A(D,s)\ge\lfloor\tau n\rfloor\}
 &\le\sum_{s=1}^{N}d_A(D,s)\\
 &=|\dom(A)\cap D|\le |W\cap D|=O(\tau^2n^3).
 \end{aligned}
\]
Together the two units therefore exclude $O(\tau N)$ symbols. For sufficiently small $\tau$ and large $n$, the number of available symbols is at least
\[
 N-O(\tau^2N)-O(\tau N)=N-O(\tau N)\ge 2.
\]
This fills $W$ properly. Every unmarked active pair $(D,s)$ began with $O(\tau^4n)\le\lfloor\tau n\rfloor$ occurrences by Lemmas~\ref{lem:saturated-loads} and~\ref{lem:balanced-loads}. The exclusion rule keeps $d_{U_3}(D,s)\le\lfloor\tau n\rfloor$.

The bands partition the grid. Each active band contributes $O(\tau^2n^3)$ cells of $W$ by Lemma~\ref{lem:segment-loads}. There are at most $n$ active bands and at most $2\tau^8n$ heavy bands by Lemma~\ref{lem:heavy-counts}. Each heavy band has $n^3$ cells, so
\[
 \begin{aligned}
 |W|&=\sum_{D\text{ active band}}|W\cap D|+\sum_{D\text{ heavy band}}|W\cap D|\\
 &\le n\cdot O(\tau^2n^3)+(2\tau^8n)n^3
 =O(\tau^2n^4)<n^4,
 \end{aligned}
\]
where the last inequality holds for sufficiently small $\tau$. Choose a cell outside $W$ and apply the same exclusions once more. At least two symbols are available, so one differs from the symbol of $S$ in that cell. Add this entry to obtain $U_4$, and write $U=U_4$. The filling $U$ extends $U_0$, every marked segment is full, and every marked band--symbol or stack--symbol pair is saturated. The geometric bounds of Lemma~\ref{lem:segment-loads} increase by at most one.

For an active symbol $s$, the exclusion rule still bounds $d_U(D,s)$ by $\lfloor\tau n\rfloor$ in each unmarked active band. In every other band, $s$ can occur at most $n$ times, once per box. Lemmas~\ref{lem:heavy-counts} and~\ref{lem:marked-pairs} bound the numbers of heavy bands and bands marked for $s$. Hence
\[
 \begin{aligned}
 \#\{\text{occurrences of }s\text{ in }U\}
 &=\sum_{D\text{ band}}d_U(D,s)\\
 &\le n\lfloor\tau n\rfloor+O(\tau^4n)n+(2\tau^8n)n
 =O(\tau N).
 \end{aligned}
\]
The three terms bound the contributions of unmarked active bands, bands marked for $s$, and heavy bands, respectively. Any completion of $U$ will therefore agree with $U_0$ and differ from $S$ in the chosen cell.

\section{Translation into a hypergraph}\label{sec:hypergraph}

\subsection{Encoding a placement}

Let $H(n)$ have six vertex parts $V_b,V_a,V_t,V_u,V_x,V_y$, each a disjoint copy of $[n]$. For example, write $b_i$ for vertex $i$ in $V_b$. The edges of $H(n)$ are precisely the sets
\[
 \begin{gathered}
 \{b_i,a_j,t_k,u_\ell\},\qquad \{b_i,a_j,x_p,y_q\},\\
 \{t_k,u_\ell,x_p,y_q\},\qquad \{b_i,t_k,x_p,y_q\},
 \end{gathered}
 \qquad i,j,k,\ell,p,q\in[n].
\]
The template $H$ has vertex set $\{b,a,t,u,x,y\}$ and four edges, in the order
\[
 (e_1,e_2,e_3,e_4)=(batu,\ baxy,\ tuxy,\ btxy).
\]
Here a string such as $batu$ denotes the set $\{b,a,t,u\}$ of part labels. Once the coordinate values are specified, the same string denotes the corresponding edge of $H(n)$. Thus $H(n)$ is the $n$-fold blowup of $H$. Each vertex of $H$ is replaced by a part of size $n$, and each template edge gives all choices of one vertex from each of its parts.

An \emph{$H$-decomposition} of $H(n)$ or of any of its subhypergraphs is a partition of its edge set into copies of $H$. Here each copy is part-preserving, meaning that it sends each vertex $z$ of $H$ to a vertex in $V_z$.

The vertices in $V_b$ and $V_t$ index the bands and stacks. Within band $b$, label its rows by $a\in[n]$, and within stack $t$, label its columns by $u\in[n]$. Thus $ba$ specifies a row, $tu$ a column, $bt$ a box and $(b,a,t,u)$ a cell. Fix a bijection $\sigma\colon[N]\to[n]\times[n]$ assigning a pair $(x,y)$ to each symbol $s$. Throughout this section we fix an arbitrary labelling of the rows within each band and of the columns within each stack, as well as an arbitrary symbol bijection $\sigma$. In Proposition~\ref{prop:relabel} we use a random choice of all three to bound the number of forbidden extensions.

A placement $p$ of symbol $s$ in cell $(b,a,t,u)$ specifies one vertex in each part, with $(x,y)=\sigma(s)$. Let $H_p$ be the copy of $H$ on these six vertices with the four template edges. Its edges $batu$, $baxy$, $tuxy$ and $btxy$ record, respectively, that the cell is filled and that the row, column and box each receive the symbol $s$.

\begin{lemma}\label{lem:filling-decomposition}
Legal fillings of the $n$-Sudoku are in bijection with $H$-decompositions of $H(n)$.
\end{lemma}
\begin{proof}
Given a legal filling, take the copy $H_p$ for every placement $p$. Each cell edge belongs to exactly one copy because each cell is filled exactly once. Each edge of type $baxy$, $tuxy$ or $btxy$ belongs to exactly one copy because each symbol occurs exactly once in the corresponding row, column or box. Hence the copies form a decomposition.

Conversely, the unique copy containing the cell edge $batu$ specifies a pair $(x,y)$. Fill that cell with $\sigma^{-1}(x,y)$. Because each row--symbol, column--symbol and box--symbol edge belongs to exactly one copy, the resulting filling is legal. The two constructions recover the original placements, and every decomposition has $n^4$ copies, one for each cell edge.
\end{proof}

For the partial filling $U$ constructed in Section~\ref{sec:counting-filling}, write $p\in U$ for its placements. Properness of $U$ ensures that the copies $H_p$ have disjoint edge sets. Remove these edge sets from $H(n)$. Since $U$ fills every cell in each heavy band and each heavy stack, every edge incident with the corresponding vertices has been removed. Discard these isolated vertices and write $V_{\mathrm{rem}}$ for the remaining vertex set. Throughout the rest of the paper, $G'$ denotes the residual hypergraph on $V_{\mathrm{rem}}$ with edge set given by
\begin{align*}
 E(G')&=E(H(n))\setminus\bigcup_{p\in U}E(H_p),\\
 |E(G')|&=|E(H(n))|-\sum_{p\in U}|E(H_p)|
 =4n^4-4|U|=4(n^4-|U|).
\end{align*}
By Lemma~\ref{lem:filling-decomposition}, completing $U$ is equivalent to finding a part-preserving $H$-decomposition of $G'$.

\subsection{The support and degrees of the residual hypergraph}

On $V_{\mathrm{rem}}=V(G')$, forbid $ba$ when row $ba$ is heavy, $tu$ when column $tu$ is heavy, $bt$ when box $bt$ is heavy, and $xy$ when symbol $xy$ is heavy. Write $\mathcal F_2$ for the set of these forbidden pairs.

A \emph{forbidden triple} is a triple of remaining vertices of one of the following four kinds.
\begin{itemize}
\item $bat$, if the horizontal segment of row $ba$ in box $bt$ is marked.
\item $btu$, if the vertical segment of column $tu$ in box $bt$ is marked.
\item $bxy$, if the pair consisting of band $b$ and symbol $\sigma^{-1}(x,y)$ is marked.
\item $txy$, if the pair consisting of stack $t$ and symbol $\sigma^{-1}(x,y)$ is marked.
\end{itemize}
Let $\mathcal F_3$ be the set of all forbidden triples. Define
\[
 \Phi=\Bigl\{F\subseteq V_{\mathrm{rem}}:\ |F\cap V_z|\le1\ (z\in V(H)),\quad
 \binom{F}{2}\cap\mathcal F_2=\varnothing,\quad
 \binom{F}{3}\cap\mathcal F_3=\varnothing\Bigr\}.
\]
All three conditions are inherited by subsets, so $\Phi$ is an abstract simplicial complex.

For any vertex set $F\subseteq V(H(n))$, define its \emph{type} by
\[
 \operatorname{type}(F)=\{z\in V(H): F\cap V_z\ne\varnothing\}.
\]
A vertex set $F$ is an \emph{admissible face} if $F\in\Phi$.

\begin{lemma}\label{lem:support}
Every residual edge is a face of $\Phi$.
\end{lemma}
\begin{proof}
A filled band or stack exhausts every constraint containing its vertex. A filled row, column or box likewise exhausts every constraint containing its coordinate pair, and a fully placed symbol exhausts its row, column and box constraints. A marked geometric segment is full, so all cell edges containing the corresponding forbidden triple have been used. These are the only template edges containing that triple. For a marked band--symbol pair, the $n$ occurrences of the symbol occupy distinct rows and distinct boxes of the band. Thus every row--symbol and box--symbol constraint containing the corresponding forbidden triple $bxy$ has been used. For a marked stack--symbol pair the same argument applies to columns and boxes.
\end{proof}

For a set $f$ of part labels, define the degree vector of $H$ at $f$ by
\[
 \begin{aligned}
 d_H(f)&=\bigl(d_H(f)_1,d_H(f)_2,d_H(f)_3,d_H(f)_4\bigr)\\
 &=\bigl(\mathbf 1_{\{f\subseteq batu\}},\mathbf 1_{\{f\subseteq baxy\}},
          \mathbf 1_{\{f\subseteq tuxy\}},\mathbf 1_{\{f\subseteq btxy\}}\bigr).
 \end{aligned}
\]
Here $\mathbf 1_{\{\cdot\}}$ denotes the indicator function, which equals $1$ when the condition in braces holds and $0$ otherwise. The four components count template edges containing $f$, in the order cell, row--symbol, column--symbol and box--symbol. For example, $ba$ is contained in the cell and row--symbol types, while $xy$ is contained in all three symbol types. The triple $btx$ is contained only in the box--symbol type, and $atx$ is contained in no template edge. Thus
\[
 \begin{aligned}
 d_H(ba)&=(1,1,0,0), & d_H(xy)&=(0,1,1,1),\\
 d_H(btx)&=(0,0,0,1), & d_H(atx)&=(0,0,0,0).
 \end{aligned}
\]
Also $d_H(\varnothing)=(1,1,1,1)$, since every template edge contains the empty set.

For a set $F$ of actual vertices of $H(n)$, define $d_{G'}(F)$ in the same order. Its $j$th component is
\[
 \bigl(d_{G'}(F)\bigr)_j
 =\#\{E\in E(G'): F\subseteq E,\ \operatorname{type}(E)=e_j\},
 \qquad 1\le j\le 4.
\]
Write $m_U(F)=\#\{p\in U:F\subseteq V(H_p)\}$ for the number of placements whose copies contain $F$ in their vertex sets.

\begin{lemma}\label{lem:degree}
Let $F$ be a vertex set of $H(n)$. If $F$ contains at most one vertex from each part and its type $f$ lies in a template edge, then
\[
 d_{G'}(F)=\bigl(n^{4-|f|}-m_U(F)\bigr)d_H(f).
\]
Every other vertex set has degree vector zero. In particular, $d_{G'}(F)=0$ if $F$ contains a discarded vertex.
\end{lemma}
\begin{proof}
Put $f=\operatorname{type}(F)$. If $F$ contains two vertices from the same part, or if no template edge contains $f$, then no edge of $H(n)$ contains $F$. In either case $d_{G'}(F)=0$.

Now suppose that $F$ contains at most one vertex from each part and that some template edge contains $f$. Fix a type $e_j$ containing $f$. An edge of $H(n)$ of type $e_j$ that contains $F$ already has its vertices fixed in the parts indexed by $f$. The other $4-|f|$ parts of $e_j$ each offer $n$ choices, giving $n^{4-|f|}$ such edges.

For each placement $p\in U$, let $E_{p,j}$ be the unique edge of $H_p$ of type $e_j$. It consists of the vertices of $H_p$ in the parts indexed by $e_j$. Since $f\subseteq e_j$, we have
\[
 F\subseteq E_{p,j}\quad\Longleftrightarrow\quad F\subseteq V(H_p).
\]
Thus each placement counted by $m_U(F)$ removes exactly one edge of type $e_j$ through $F$. The edge sets of the copies $H_p$ are disjoint, so these deletions are counted once each. Hence
\[
 \bigl(d_{G'}(F)\bigr)_j
 =n^{4-|f|}-\sum_{p\in U}\mathbf 1_{\{F\subseteq V(H_p)\}}
 =n^{4-|f|}-m_U(F).
\]
For a type $e_j$ that does not contain $f$, the $j$th component is zero. Since $d_H(f)_j=\mathbf 1_{\{f\subseteq e_j\}}$, the four components give the claimed vector identity.

Finally, if $F$ contains a discarded vertex, no edge of $G'$ contains $F$, since $V(G')=V_{\mathrm{rem}}$.
\end{proof}

Before the placements are removed, there are $n^2$ possible rows, $n^2$ columns and $n^2$ boxes for this symbol. Each occurrence in $U$ uses one constraint of each kind.

\section{Random relabelling}\label{sec:relabel}

We now choose the symbol labelling $\sigma$ and the local row and column labels used in Section~\ref{sec:hypergraph}. Each choice leaves the physical filling $U$ unchanged. We seek labels for which every admissible face has few forbidden extensions, even when the face specifies only one coordinate of a symbol.

For an admissible face $F$ and a part $V_z$ with $F\cap V_z=\varnothing$, an \emph{extension of $F$ in $V_z$} is a set $F\cup\{w\}$ obtained by choosing a remaining vertex $w\in V_z$.

\begin{proposition}\label{prop:relabel}
For all sufficiently small fixed $\tau>0$ and sufficiently large $n$, there is a choice of the symbol bijection $\sigma\colon[N]\to[n]^2$ and the local row and column labels with the following property. For every admissible face $F$ with $|F|\in\{1,2,3\}$ and every part $V_z$ disjoint from $F$, the number of extensions $F\cup\{w\}$ in $V_z$ that satisfy the corresponding condition below is $O(\tau n)$, uniformly over $F$ and $V_z$.
\begin{enumerate}
\item If $|F|=1$, then $F\cup\{w\}$ is a forbidden pair.
\item If $|F|=2$, then $F\cup\{w\}$ is a forbidden triple.
\item If $|F|=3$, then $F\cup\{w\}$ is a face of $\Phi$ and an edge of $H(n)$ deleted by a placement of $U$.
\end{enumerate}
\end{proposition}

\begin{proof}
Choose $\sigma$, the row labelling in each band and the column labelling in each stack independently and uniformly. Let $\mathcal T$ consist of the tests $T=(\mathcal A,\ell)$ specified in the three cases below. In each test, $\mathcal A$ consists of the rows, columns or symbols satisfying the  forbidden condition in that case, and $\ell$ specifies a row label, a column label or one symbol coordinate. We write $\ell=(p,t)$, where $p\in\{a,u,x,y\}$ is the label type and $t\in[n]$ is its value.  Let $\mathcal R_\ell$ be the random set of objects receiving that label. For a row label it consists of one row per band, for a column label of one column per stack, and for a symbol coordinate of a uniform $n$-subset of the $N=n^2$ symbols. Define
\[
 Z_T:=|\mathcal A\cap\mathcal R_\ell|
 =\sum_{v\in\mathcal A}\mathbf 1_{\{v\in\mathcal R_\ell\}},
 \qquad \E Z_T=|\mathcal A|/n.
\]

An example can better illustrate this definition. For the heavy row test, let $\mathcal R$ be the set of rows in their original positions and let $a(r)$ be the random local label of row $r$. To count heavy rows with local label $2$, take
\[
 \begin{aligned}
 \ell&=(a,2),\\
 \mathcal A&=\{r\in\mathcal R:\ |\dom(U_0)\cap r|\ge\tau^{16}N\},\\
 \mathcal R_\ell&=\{r\in\mathcal R:\ a(r)=2\}.
 \end{aligned}
\]
The set $\mathcal A$ is determined by the initial clues thus is fixed. Each band contributes one row to $\mathcal R_\ell$, so $Z_T$ counts the bands in which the row labelled $2$ is heavy.

Suppose a band $D$ contains exactly one heavy row, $r_\star$, as in the following figure. Its contribution to $Z_T$ is
\[
 Z_{T,D}:=\bigl|\{r\in\mathcal A:r\subseteq D,\ a(r)=2\}\bigr|
 =\mathbf 1_{\{a(r_\star)=2\}}.
\]
Of the $n!$ possible row labellings in $D$, exactly $(n-1)!$ give $r_\star$ the label $2$. Hence
\[
 \Prb(Z_{T,D}=1)=\Prb(a(r_\star)=2)=\frac{(n-1)!}{n!}=\frac1n.
\]

\begin{figure}[H]
\centering
\begin{tikzpicture}[x=5.1mm,y=5.1mm]
  \fill[blue!16] (0,1) rectangle (9,2);
  \draw[black!45,line width=.35pt] (0,0) grid (9,3);
  \draw[line width=.8pt] (0,0) rectangle (9,3);
  \foreach \x in {3,6}{\draw[line width=.8pt] (\x,0) -- (\x,3);}
  \node[anchor=east] at (-.25,1.5) {$r_\star$};
  \node[font=\small] at (11.5,3.42) {Local label};
  \node at (11.5,2.5) {$3$};
  \node[text=blue!60!black] at (11.5,1.5) {$\mathbf{2}$};
  \node at (11.5,.5) {$1$};
\end{tikzpicture}

\label{fig:heavy-row-label}
\end{figure}

The proposition asks for an extension bound for each type of $F$ and each part from which we add a vertex. We call a bound \emph{deterministic} if it holds for every labelling. Each deterministic bound follows directly from the counting lemmas in Section~\ref{sec:counting-filling}. In each remaining case, the number of bad extensions is at most $Z_T$ for the corresponding test $T$.

For example, consider extensions to forbidden triples of type $bat$. With $ba$ fixed, the admissible face $F$ specifies a single active row $r$. A stack $t$ gives a forbidden triple exactly when the horizontal segment of $r$ in that stack is marked. This statement is deterministic, and Lemma~\ref{clm:marked-segments} gives $O(\tau^2n)$ such stacks for every labelling.

With $at$ fixed, take $\mathcal A$ to be the rows with a marked horizontal segment in stack $t$, and let $\ell$ be the given local row label. Each band $b$ that gives a forbidden triple $bat$ contributes its row with label $\ell$ to $Z_T$. Distinct bands contribute distinct rows, so there are at most $Z_T$ forbidden choices of $b$. This statement is not deterministic.

Therefore it suffices to find a single labelling for which $Z_T=O(\tau n)$ for every $T\in\mathcal T$.

Now we bound the size of $\mathcal{A}$ by discussing all the cases:

\emph{Forbidden pairs.} If $F$ fixes a local row label, a local column label or one symbol coordinate, take $\mathcal A$ to be the set of heavy rows, heavy columns or heavy symbols, respectively. Lemma~\ref{lem:heavy-counts} gives $|\mathcal A|\le\tau^{16}N$ in each case.

\emph{Forbidden triples.} For $bat$ with $at$ fixed, take $\mathcal A$ to be the rows with a marked horizontal segment in stack $t$. Lemma~\ref{clm:marked-segments} gives $|\mathcal A|=O(\tau^2N)$. For $bxy$ with $bx$ or $by$ fixed, take $\mathcal A$ to be the symbols marked in band $b$. Lemma~\ref{lem:marked-pairs} gives $|\mathcal A|=O(\tau^4N)$.

\emph{Deleted edges.} For $batu$ with $bau$ fixed, take $\mathcal A$ to be the columns containing a filled cell in row $ba$. For $baxy$, $tuxy$ or $btxy$ with a row, column or box and one symbol coordinate fixed, take $\mathcal A$ to be the symbols already present in that unit. These sets have size $O(\tau^2N)$ by Lemma~\ref{lem:segment-loads} and the final placement in $U$. For $baxy$ with $axy$ fixed, take $\mathcal A$ to be the rows containing the active symbol $xy$. There are $O(\tau N)$ such rows by Section~\ref{sec:counting-filling}.

Thus, for every test $T=(\mathcal A,\ell)$, $|\mathcal A|\le C\tau N$ for an absolute $C$.
Fix a $k$-element subset $B\subseteq\mathcal A$. If $B$ consists of rows and two of them lie in the same band, then $\Prb(B\subseteq\mathcal R_\ell)=0$ because each band has exactly one row with the specified label. If the rows lie in distinct bands, each receives the specified label with probability $1/n$, independently across bands. In this case $\Prb(B\subseteq\mathcal R_\ell)=n^{-k}$. For columns, the same argument uses stacks in place of bands.

If $B$ consists of symbols and $k\le n$, exactly $\binom{N-k}{n-k}$ of the $\binom{N}{n}$ equally likely choices of $\mathcal R_\ell$ contain $B$. Therefore
\[
 \Prb(B\subseteq\mathcal R_\ell)
 =\frac{\binom{N-k}{n-k}}{\binom{N}{n}}
 =\prod_{j=0}^{k-1}\frac{n-j}{N-j}
 \le\left(\frac{n}{N}\right)^k=n^{-k},
\]
since $(n-j)/(N-j)\le n/N$ for every $0\le j<k$. 

Now take $k=\lceil 2eC\tau n\rceil$. If $Z_T\ge k$, then $\mathcal R_\ell$ contains at least one $k$-element subset of $\mathcal A$. A union bound over these subsets gives
\[
 \Prb(Z_T\ge k)\le\binom{|\mathcal A|}{k}n^{-k}
 \le\left(\frac{e|\mathcal A|}{nk}\right)^k\le 2^{-k}.
\]
To count these tests, recall that there are $4n$ possible labels $\ell$ in total, namely $n$ of each kind $a,u,x,y$. For forbidden pairs, the kind of label determines which of the three sets of heavy rows, heavy columns or heavy symbols serves as $\mathcal A$. For forbidden triples, we additionally specify one band or stack (at most $2n$ choices), and for deleted edges, one row, column, box or symbol (at most $4N$ choices). In each case the specified object and label determine the candidate set as described above. Thus, 
\[
 |\mathcal T|\le 4n+(2n)(4n)+(4N)(4n)=O(n^3).
\]
For fixed $\tau$, the union bound gives
\[
 \Prb\!\left(\exists T\in\mathcal T:\ Z_T\ge k\right)
 \le \sum_{T\in\mathcal T}\Prb(Z_T\ge k)
 \le |\mathcal T|\,2^{-k}=o(1).
\]
Thus some labelling satisfies $Z_T<k$ for every $T\in\mathcal T$ simultaneously.
\end{proof}

Fix labels with the property in Proposition~\ref{prop:relabel} for the rest of the proof.

\section{Completion by hypergraph decomposition}\label{sec:decomposition}

By Lemma~\ref{lem:filling-decomposition}, it suffices to find an $H$-decomposition of $G'$. We use the complex $\Phi$ on $V(G')=V_{\mathrm{rem}}$ from Section~\ref{sec:hypergraph} and write $m=|V(\Phi)|$. A \emph{supported copy} of $H$ is a copy of $H$ in $G'$ whose six vertices form a face of $\Phi$.

\begin{definition}\label{def:sudoku-regularity}
Let $c_*$ and $\omega$ be positive real numbers. The hypergraph $G'$ is \emph{$(c_*,\omega)$-regular in $\Phi$} if one can assign a weight $w_Q$ to each supported copy $Q$ of $H$ so that
\[
 \begin{aligned}
 \omega m^{-2}&\le w_Q\le\omega^{-1}m^{-2}
 &&\text{for every supported copy }Q,\\
 1-c_*&\le\sum_{Q:\,e\in E(Q)} w_Q\le 1+c_*
 &&\text{for every }e\in E(G').
 \end{aligned}
\]
\end{definition}

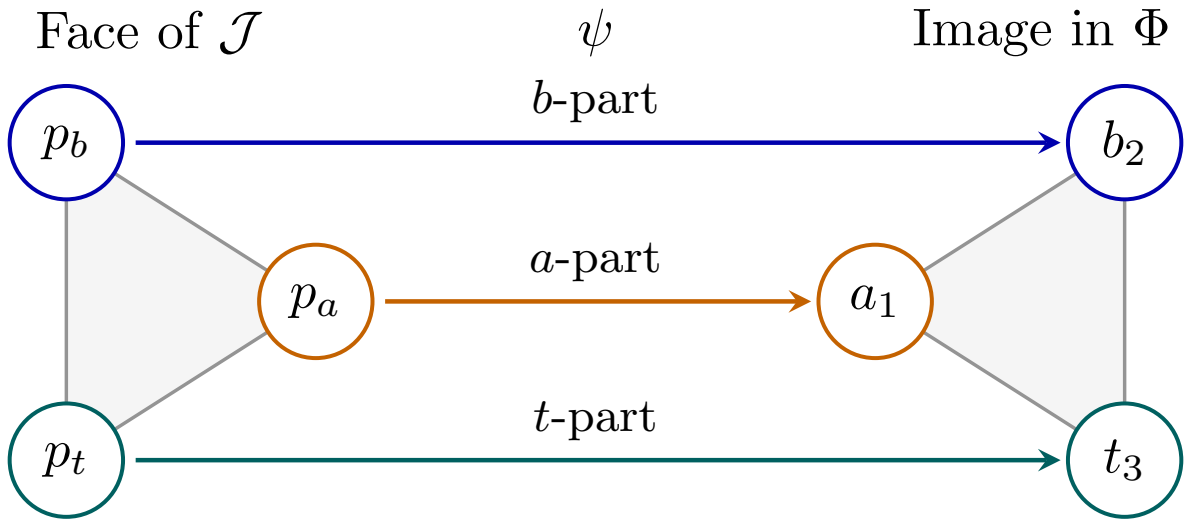
\begin{figure}[H]
\centering
\begin{tikzpicture}[x=1cm,y=1cm,>=stealth,
  vertex/.style={circle,fill=white,inner sep=1pt,minimum size=7.5mm,line width=.75pt},
  face/.style={draw=black!42,fill=black!4,line width=.65pt},
  mapping/.style={->,line width=.85pt,shorten <=2pt,shorten >=1pt}]
  \coordinate (pb) at (0,1.05);    \coordinate (ib) at (7.0,1.05);
  \coordinate (pa) at (1.65,0);    \coordinate (ia) at (5.35,0);
  \coordinate (pt) at (0,-1.05);   \coordinate (it) at (7.0,-1.05);
  \draw[face] (pb)--(pa)--(pt)--cycle;
  \draw[face] (ib)--(ia)--(it)--cycle;
  \node at (.55,1.78) {Face of $\mathcal J$};
  \node at (3.5,1.78) {$\psi$};
  \node at (6.45,1.78) {Image in $\Phi$};
  \foreach \from/\to/\p/\q/\part/\ink in {
      pb/ib/p_b/b_2/b/blue!68!black,
      pa/ia/p_a/a_1/a/orange!77!black,
      pt/it/p_t/t_3/t/teal!75!black}{
    \node[vertex,draw=\ink] (s-\part) at (\from) {$\p$};
    \node[vertex,draw=\ink] (d-\part) at (\to) {$\q$};
    \draw[mapping,\ink] (s-\part.east) -- node[above,font=\small,text=black] {$\part$-part} (d-\part.west);
  }
\end{tikzpicture}
\caption{A part-preserving map on a face of type $bat$. Only the three parts met by the face are shown.}
\label{fig:part-preserving-map}
\end{figure}

A simplicial complex is \emph{$r$-partite} if its vertex set is partitioned into $r$ labelled parts and every face contains at most one vertex from each part. Here the six parts are labelled $b,a,t,u,x,y$, one for each vertex of $H$. A part-preserving map sends each vertex to a vertex in the part with the same label, as illustrated in Figure~\ref{fig:part-preserving-map}.

\begin{definition}\label{def:sudoku-extendability}
Let $\omega$ be a positive real number and $h$ a positive integer. Let $\mathcal J$ be a six-partite simplicial complex with at most $h$ vertices in each part. Fix any $A\subseteq V(\mathcal J)$ and any injective, part-preserving map $\psi\colon A\to V(\Phi)$ that sends each face of $\mathcal J$ contained in $A$ to a face of $\Phi$. Specify any collection $\mathcal E$ of four-vertex faces of $\mathcal J$, each of a template edge type and each containing at least one vertex outside $A$.

There are $v=|V(\mathcal J)\setminus A|$ vertices whose images remain to be chosen. Count the injective, part-preserving extensions of $\psi$ to all of $V(\mathcal J)$ that send every face of $\mathcal J$ to a face of $\Phi$ and every member of $\mathcal E$ to an edge of $G'$.

We call $(\Phi,G')$ \emph{$(\omega,h)$-extendable} if, for every choice of $\mathcal J,A,\psi,\mathcal E$ as above, there are at least $\omega m^v$ such extensions.
\end{definition}

The six parts have distinct labels, so each face has a unique part-preserving labelling. The following form of Keevash's partite decomposition theorem suffices for our application~\cite[Theorem~7.6]{Keevash}.

\begin{decompositiontheorem}\label{thm:partite-decomposition}
For our template $H$, there are an integer $h\ge 2$ and a constant $\omega_0>0$ with the following property. Fix $0<\omega<\omega_0$ and put $c_*=\omega^{h^{20}}$. For all sufficiently large $n$, suppose that each of the six parts of $\Phi$ has between $n/2$ and $n$ vertices and that every edge of the simple hypergraph $G'$ is a face of $\Phi$ of a template edge type. Suppose also that $d_{G'}(F)\in\mathbb Z\,d_H(\operatorname{type}(F))$ for every $F\subseteq V(\Phi)$ that meets each part at most once. If $G'$ is $(c_*,\omega)$-regular in $\Phi$ and $(\Phi,G')$ is $(\omega,h)$-extendable, then $G'$ has a part-preserving $H$-decomposition.
\end{decompositiontheorem}

\begin{proof}[Proof of Theorem~\ref{thm:clues}]
Let $h\ge 2$ and $\omega_0>0$ be given by Theorem~\ref{thm:partite-decomposition}. Fix
\[
 0<\omega<\min\{\omega_0,12^{-6h}\},\qquad
 c_*=\omega^{h^{20}},\qquad
 K=\binom{6h}{1}+\binom{6h}{2}+\binom{6h}{3},
\]
and note that $\omega<12^{-12}<1/36$ $c_*<1$. Let $L$ be an absolute constant such that each bound in Proposition~\ref{prop:relabel} is at most $L\tau n$. Choose $\tau>0$ small enough for Section~\ref{sec:counting-filling} and Proposition~\ref{prop:relabel}, and so that $2\tau^8+KL\tau<c_*/4$. Set $\varepsilon=\tau^{32}$. Finally, choose $n_0$ large enough for Section~\ref{sec:counting-filling} and Proposition~\ref{prop:relabel} (with this $\tau$), for Theorem~\ref{thm:partite-decomposition} (with this $\omega$), and so that $h/n_0<c_*/4$. All these constants are independent of the grid and its clues.

Fix $n\ge n_0$, a legal filling $S$, and a clue set $P$ with $|P|\le \varepsilon n^4$. Starting from $U_0=S|_P$, Section~\ref{sec:counting-filling} produces a proper partial filling $U$ extending $U_0$ that differs from $S$ in one cell outside $P$. Choose a labelling satisfying Proposition~\ref{prop:relabel}, and let $G'$ and $\Phi$ be the resulting residual hypergraph and complex on $V_{\mathrm{rem}}$, with $m=|V(\Phi)|$. Set
\[
 \eta:=2\tau^8+KL\tau+\frac{h}{n}<\frac{c_*}{2}<\frac{1}{2}.
\]

We verify the hypotheses of Theorem~\ref{thm:partite-decomposition}. Only vertices in $V_b$ and $V_t$ were discarded, at most $2\tau^8n<n/2$ from each by Lemma~\ref{lem:heavy-counts}, while the other four parts retain all $n$ vertices. Hence every part of $\Phi$ has between $n/2$ and $n$ vertices, and $n\le m\le 6n$. As a subhypergraph of $H(n)$, $G'$ is simple and every edge has a template type; every edge is a face of $\Phi$ by Lemma~\ref{lem:support}. The divisibility condition $d_{G'}(F)\in\mathbb Z\,d_H(\operatorname{type}(F))$ is given directly by Lemma~\ref{lem:degree}.

\emph{Greedy extension count.} We claim that for every choice of $\mathcal J,A,\psi,\mathcal E$ as in Definition~\ref{def:sudoku-extendability}, there are at least $((1-\eta)n)^v$ valid extensions of $\psi$, where $v=|V(\mathcal J)\setminus A|$. When $v=0$, $\psi$ itself is the unique extension and the bound reads $1\ge 1$. Otherwise, order $V(\mathcal J)\setminus A$ as $p_1,\ldots,p_v$ and assign images one by one. Suppose we have already extended $\psi$ to an injective, part-preserving map $\tilde\psi$ on $A_i:=A\cup\{p_1,\ldots,p_i\}$ ($0\le i<v$) sending every face of $\mathcal J$ in $A_i$ into $\Phi$ and every member of $\mathcal E$ in $A_i$ into $G'$ (for $i=0$ this holds by assumption on $\psi$, since no member of $\mathcal E$ lies in $A$).

Let $z$ be the part of $p_{i+1}$. We choose $w=\tilde\psi(p_{i+1})\in V_z\cap V_{\mathrm{rem}}$ as follows. First, avoid the vertices of $V_z$ already used by $\tilde\psi$; since $\mathcal J$ has at most $h$ vertices in each part, fewer than $h$ choices are excluded. Next, for every face of $\mathcal J$ contained in $A_i\cup\{p_{i+1}\}$ and containing $p_{i+1}$, its remaining vertices already map to a face of $\Phi$ disjoint from $V_z$. Because $\mathcal J$ is a simplicial complex, its image lies in $\Phi$ provided that:
\begin{itemize}
\item $\{\tilde\psi(q),w\}\notin\mathcal F_2$ whenever $q\in A_i$ and $\{q,p_{i+1}\}\in\mathcal J$;
\item $\{\tilde\psi(q_1),\tilde\psi(q_2),w\}\notin\mathcal F_3$ whenever $\{q_1,q_2\}\subseteq A_i$ and $\{q_1,q_2,p_{i+1}\}\in\mathcal J$.
\end{itemize}
Once $w$ satisfies these two conditions, every $e'\in\mathcal E$ completed at this step maps to a template-typed edge of $H(n)$ that is also a face of $\Phi$; it therefore lies in $E(G')$ unless it was deleted by a placement of $U$.

Each check above corresponds to a subset of $A_i$ of size $1$, $2$ or $3$, whose image is an admissible face of $\Phi$ disjoint from $V_z$. Since $|A_i|<|V(\mathcal J)|\le 6h$, there are at most $K$ checks in total, and Proposition~\ref{prop:relabel} excludes at most $L\tau n$ vertices for each. Together with at most $2\tau^8n$ discarded vertices of $V_z$ and fewer than $h$ already-used vertices in $V_z$, at least
\[
 n-2\tau^8n-h-KL\tau n=(1-\eta)n
\]
valid choices remain for $w$. Multiplying over $i=0,\ldots,v-1$ yields at least $((1-\eta)n)^v$ distinct valid extensions, proving the claim.

\emph{Extendability.} Since $1-\eta>1/2$, $m\le 6n$ and $0\le v\le 6h$, the claim immediately gives
\[
 \bigl((1-\eta)n\bigr)^v\ge (n/2)^v\ge (m/12)^v=12^{-v}m^v\ge 12^{-6h}m^v>\omega m^v,
\]
so $(\Phi,G')$ is $(\omega,h)$-extendable.

\emph{Regularity.} Fix $e\in E(G')$ and let $\mathcal Q_e$ be the set of supported copies of $H$ in $G'$ containing $e$. Take $\mathcal J$ to be the full simplex on $V(H)$ (one vertex per part), $A=\operatorname{type}(e)$, $\psi\colon A\to e$ the unique part-preserving bijection, and $\mathcal E=E(H)\setminus\{A\}$. Because $e\in\Phi$, these data satisfy Definition~\ref{def:sudoku-extendability} with $v=2$, and valid extensions of $\psi$ correspond bijectively to copies in $\mathcal Q_e$. The claim and the trivial bound on the two missing parts therefore give
\[
 (1-c_*)n^2<(1-\eta)^2n^2\le |\mathcal Q_e|\le n^2,
\]
where we used $(1-\eta)^2>1-2\eta>1-c_*$. Assign uniform weight $w_Q=n^{-2}$ to every supported copy $Q$. From $n\le m\le 6n$ and $\omega<1/36<1$ we have
\[
 \omega m^{-2}<m^{-2}\le w_Q\le 36m^{-2}<\omega^{-1}m^{-2},
\]
and for every $e\in E(G')$,
\[
 1-c_*<\frac{|\mathcal Q_e|}{n^2}=\sum_{Q\in\mathcal Q_e}w_Q\le 1<1+c_*.
\]
Thus $G'$ is $(c_*,\omega)$-regular in $\Phi$.

By Theorem~\ref{thm:partite-decomposition}, $G'$ admits a part-preserving $H$-decomposition. Adjoining the edge-disjoint copies $\{H_p:p\in U\}$ yields an $H$-decomposition of $H(n)$, which by Lemma~\ref{lem:filling-decomposition} corresponds to a legal filling $S'$ extending $U$. Then $S'$ agrees with $S$ on $P$ and differs from $S$ at the extra cell filled in $U$, so $S'\ne S$. As $S$ and $P$ were arbitrary, $c(n)>\varepsilon n^4$ for every $n\ge n_0$.

For the upper bound, identify $[n]$ with $\mathbb Z/n\mathbb Z$ and assign symbol $(a+t,b+u)$ to cell $(b,a,t,u)$. Fixing any symbol $(x,y)$ together with a row $(b,a)$, column $(t,u)$ or box $(b,t)$ uniquely determines the remaining two coordinates, so this is a legal filling of the $n$-Sudoku. Taking all $n^4$ entries yields a defining set, hence $c(n)\le n^4$, and consequently $c(n)=\Theta(n^4)$.
\end{proof}

\section*{Acknowledgements}
I independently formulated the question studied in this paper. Mahdian and Mahmoodian had previously conjectured the order of growth proved here~\cite{Mahdian}. I used GPT-6.2 Astra to generate the entire proof and help with writing. I have personally verified every step of the argument and take full responsibility for its correctness.

\bibliographystyle{unsrturl}
\bibliography{references}
\par\bigskip
\begin{samepage}
\footnotesize
\noindent\textsc{Jingqi Li, Fudan University}\par\nopagebreak
\noindent\textit{Email address:}
\href{mailto:leejingqi3@gmail.com}{\texttt{leejingqi3@gmail.com}}\par
\end{samepage}
\end{document}